\documentclass[11pt,reqno]{amsart}
\usepackage[letterpaper,textwidth=6.08in,textheight=8.72in,headheight=14pt,headsep=20pt,footskip=26pt]{geometry}
\usepackage[T1]{fontenc}
\usepackage{lmodern,amsmath,amssymb,mathtools,microtype}
\usepackage{xcolor}
\definecolor{deep}{HTML}{174A65}
\usepackage[colorlinks=true,linkcolor=deep,citecolor=deep,urlcolor=deep,bookmarksnumbered=true,
 pdftitle={Pair correlation of quadratic sequences at the mean spacing}]{hyperref}
\usepackage{bookmark}
\allowdisplaybreaks[1]
\numberwithin{equation}{section}
\newtheorem{thm}{Theorem}[section]
\newtheorem{prop}[thm]{Proposition}
\newtheorem*{ntlinear}{Nair--Tenenbaum estimate for linear polynomials}
\newtheorem{lem}[thm]{Lemma}

\theoremstyle{remark}
\newtheorem{rem}[thm]{Remark}
\newcommand{\R}{\mathbb R}\newcommand{\Z}{\mathbb Z}
\newcommand{\F}{\mathbb F}
\newcommand{\E}{\mathbb E}\newcommand{\Prob}{\mathbb P}
\newcommand{\proj}{\mathbb P^1}
\newcommand{\X}{\mathcal X}\newcommand{\PP}{\mathcal P}
\newcommand{\QQ}{\mathcal Q}\newcommand{\B}{\mathcal B}
\newcommand{\ind}{\mathbf 1}\newcommand{\cD}{\mathcal D}
\newcommand{\dist}[1]{\left\lVert#1\right\rVert_{\R/\Z}}
\newcommand{\SL}{\mathrm{SL}}\newcommand{\SO}{\mathrm{SO}}
\newcommand{\KL}{D_{\mathrm{KL}}}
\newcommand{\vol}{\mathrm{vol}}
\newcommand{\eps}{\varepsilon}
\newcommand{\dd}{\,\mathrm d}
\newcommand{\htx}[1]{\alpha(#1)}
\newcommand{\hh}[1]{\alpha(#1)^2}
\newcommand{\sm}[1]{\alpha(#1)^{-1}}
\newcommand{\arxiv}[1]{\href{https://arxiv.org/abs/#1}{arXiv:#1}}
\title[Quadratic pair correlation at the mean spacing]{Pair correlation of quadratic sequences\\ at the mean spacing}
\author{Thomas Hille}
\date{December 25, 2026. Working manuscript}
\hypersetup{pdfauthor={Thomas Hille}}
\begin{document}
\begin{abstract}
We prove that $\xi n^2$ modulo one has Poissonian pair
correlation for every irrational $\xi$ of irrationality exponent less
than three. The argument combines Hecke averages on congruence covers
with a determinant estimate to prove equidistribution of sparse samples
on closed horocycles.
\end{abstract}
\maketitle

\section{Introduction}\label{sec:intro}

For a sequence $\{\theta_n\}_{n\ge1}$ of real numbers, a bounded interval
$I=[a,b]$ and $0\le\sigma<2$, write, as in \cite{Hil},
\begin{equation}\label{eq:def}
 R_2^\sigma(I,\{\theta_n\}_n,N)
 =\frac{1}{N^{2-\sigma}}
 \#\left\{1\le j\ne k\le N:
   \theta_j-\theta_k\in N^{-\sigma}I+\Z\right\}.
\end{equation}
The normalization is that of ordered pairs. The value $\sigma=1$
corresponds to the mean spacing. We consider $\theta_n=\xi n^2$ and assume
that for some fixed $2\le\kappa<3$ and $c>0$ we have
\begin{equation}\label{eq:dioph}
 \dist{j\xi}\ge c j^{1-\kappa}\qquad (j\ge1).
\end{equation}
Allowing the choice of $\kappa$ makes this equivalent to irrationality
exponent strictly less than three. Implied constants may depend on
$c,\kappa$; no uniformity as $\kappa\uparrow3$ is asserted.
We use $\xi$ for the parameter of the
quadratic sequence to reserve $\alpha$ for the Margulis function on lattices.

\begin{thm}[Pair correlation]\label{thm:pc}
Suppose that $\xi$ satisfies \eqref{eq:dioph}. For every bounded interval $I$,
\[
 \lim_{N\to\infty} R_2^1(I,\{\xi n^2\}_n,N)=|I|.
\]
In particular, for each fixed $s\ge0$,
\begin{equation}\label{eq:HB}
 \lim_{N\to\infty}\frac1N
 \#\{1\le j<k\le N:\dist{\xi(j^2-k^2)}\le s/N\}=s.
\end{equation}
\end{thm}

Theorem~\ref{thm:pc} applies to every real algebraic irrational $\xi$
by Roth's theorem \cite{Roth}, and to $\xi=\pi$ by the recent result
of OpenAI \cite{OAI}. In both cases the irrationality exponent is two.

For irrationality exponent two, \eqref{eq:HB} is Conjecture~1 of Heath-Brown \cite{HB}. Rudnick
and Sarnak \cite{RS} proved the pair correlation limit for almost every
coefficient. Marklof and Str\"ombergsson \cite[Prop.~8.1]{MS} gave a
dynamical criterion for this limit: it suffices to prove equidistribution
of the Kronecker sequence $h\xi$, $1\le h\le N$, on closed horocycles
at height $y\asymp N^{-2}$ for a class of unbounded test functions on
the level-four quotient. They verified this criterion for almost every
$\xi$ \cite[Thm.~$2'$]{MS}.

For a prescribed $\xi$, Hille \cite[Thm.~1.1]{Hil} proved that
$R_2^\sigma(I,\{\xi n^2\}_n,N)\to |I|$ for $0<\sigma<1$ provided
$\dist{j\xi}\gg j^{1-\kappa}$ for some $2\le\kappa<1+2/\sigma$.
The metric result of \cite[Thm.~1.3]{Hil} extends beyond $\sigma=1$.
Our approach to the endpoint $\sigma=1$ is to establish the
equidistribution required by Marklof and Str\"ombergsson for each
$\xi$ satisfying \eqref{eq:dioph}; see Theorem~\ref{thm:equid} below.

\subsection{Why the strict inequality is necessary}
Rudnick and Sarnak \cite{RS} observed the obstruction from good rational
approximations; see also Heath-Brown \cite[after Conjecture~1]{HB}.
We recall a concrete example to illustrate that the conclusion can fail
even when $\inf_{j\ge1}j^2\dist{j\xi}>0$.
Take $\xi=[0;2,a_2,\ldots]$ with $a_{n+1}=100q_n$ for $n\ge1$,
where $p_n/q_n$ denotes the $n$th convergent. Then
$100q_n^2\le q_{n+1}\le101q_n^2$.
For $q_n\le j<q_{n+1}$ best approximation gives
\[
 \dist{j\xi}\ge\dist{q_n\xi}>
 (q_n+q_{n+1})^{-1}\ge (102j^2)^{-1}.
\]
On the other hand $|\xi-p_n/q_n|<1/(100q_n^3)$, so the irrationality
exponent is exactly three. Put $q=q_n$, $N=2q$. For $1\le k\le q$,
the difference $(k+q)^2-k^2$ is a multiple of $q$ of size at most $3q^2$.
Thus
\[
 N\dist{\xi((k+q)^2-k^2)}<6/100.
\]
The normalized unordered count in \eqref{eq:HB} at $s=1/10$ is at
least $1/2$ along this subsequence. Hence the threshold is sharp
for a statement about all parameters in a Diophantine class.

\subsection{The lattice statement}
Put $G=\SL_2(\R)$, $\Gamma=\SL_2(\Z)$ and
$\Gamma_s=\Gamma_0(s)=\{\gamma\in\Gamma:s\mid\gamma_{21}\}$.
We use column lattices, and write $\X_s=G/\Gamma_s$, $\X=\X_1$ and
$\mu_s$ for the invariant probability on $\X_s$. Our one-parameter subgroups
are
\begin{equation}\label{eq:flows}
 a_t=\begin{pmatrix}e^t&0\\0&e^{-t}\end{pmatrix},\qquad
 u_x=\begin{pmatrix}1&x\\0&1\end{pmatrix},\qquad
 a_tu_xa_{-t}=u_{e^{2t}x}.
\end{equation}
For a lattice $\Delta$ let
\begin{equation}\label{eq:alpha}
 \alpha(\Delta)=\sup_{v\in\Delta\setminus\{0\}}\frac{1}{\|v\|_2},\qquad
 \Delta_P^x=a_{\log P}u_x\Z^2 .
\end{equation}
On each cover $\X_s$ we use the pullback of this function under
$\X_s\to\X$, that is, $\alpha(g\Gamma_s)=\alpha(g\Z^2)$.
We call $\alpha$ the \emph{Margulis function}. It is the rank-one
function $\alpha_1$ of Eskin, Margulis and Mozes \cite{EMM}: the
covolume of a primitive rank-one sublattice is the length of its
generator. Thus $\sm{\Delta}$ is the first
successive minimum, denoted by $a(\Delta)$ in \cite[\S4.1]{Hil}.

Fix $T=\log N+\lambda$ with $\lambda$ in a compact subset of $\R$.
We allow $\theta=\theta_N$ satisfying
\begin{equation}\label{eq:pert}
 |\theta-\xi|\le N^{-3+\eta_N},\qquad \eta_N\ge0,\quad \eta_N\to0 .
\end{equation}
The sequence $\eta_N$ is fixed throughout. Put
\[
 x_h=a_Tu_{h\theta}\Gamma_r\in\X_r .
\]
A perturbation of size $N^{-3}$ can move the last points a bounded
distance in the expanding horocycle direction. Thus uniformity in
\eqref{eq:pert} does not follow just from continuity.

\begin{thm}[Sampled horocycles]\label{thm:equid}
Let $r\ge1$ be fixed and let $\mu_r$ denote the $G$-invariant
probability measure on $\X_r=G/\Gamma_r$. Suppose that $\xi$ satisfies \eqref{eq:dioph}.
If $F$ is continuous on $\X_r$ and $|F(x)|\ll_F 1+\htx{x}$, then
\begin{equation}\label{eq:equid}
 \frac1N\sum_{h=1}^N F(x_h)\longrightarrow \int_{\X_r}F\dd\mu_r
\end{equation}
uniformly in $\lambda$ and $\theta$ as above.
\end{thm}

Inversion sends $x_h$ to $\Gamma_r u_{-h\theta}a_{-T}$. In the upper
half-plane coordinates of Marklof and Str\"ombergsson \cite{MS} this is
$(-h\theta+i e^{-2T},0)$. In particular, $N$ points are sampled on a
horocycle whose length is of order $N^2$. At level one the modular
height is $\hh{x_h}$; at any fixed level the normalized cusp heights are
comparable to it. The image of $\Gamma_1(4)$ in $\mathrm{PSL}_2(\R)$
equals the image of $\Gamma_0(4)$, since the two diagonal entries of a
matrix in the latter group are simultaneously $1$ or $-1$ modulo four.
Consequently \cite[Prop.~8.1]{MS} gives Theorem~\ref{thm:pc} from
Theorem~\ref{thm:equid} with $r=4$ and the reflected parameter.
Section~\ref{sec:pairs} gives a direct argument requiring only $r=1$.

\subsection{The two estimates at the endpoint}
It is useful to see why improving the Diophantine estimates alone does
not appear sufficient. In the spectral expansion of
\cite[(6.4)--(6.7)]{MS}, a bound $|c_n|\ll_\eps |n|^{\beta+\eps}$
for normalized Fourier coefficients leads, at height $y=M^{-\nu}$, to
a term $M^{-1+\nu(1/2+\beta)+O(\eps)}$, where $M$ is the number of
samples. Even at $\beta=0$ this gives no decay for $\nu=2$.
Remark~6.4 of \cite{MS} explains the limitation of termwise estimation.

On the other hand, the passage to lattice counts in
\cite[\S\S3--4]{Hil} gives, for the error $E_N^\sigma$ with fixed
smooth tests,
\begin{equation}\label{eq:hil}
 |E_N^\sigma|\ll_\eps N^{\sigma-1+\eps}
     +N^{\sigma-(2+\sigma)/\kappa+\eps(1-1/\kappa)}
\end{equation}
At $\sigma=1$, for fixed $\kappa<3$ and sufficiently small $\eps>0$,
the second term tends to zero, whereas the first gives no decay.

In fact the positive sum itself shows the problem. In the notation of
the proof of \cite[Lemma~4.4]{Hil}, set the shift and the parity parameter
equal to zero. For each $h$ there are $1\le k\le N$ and $j\in\Z$ with
$|4h\xi k-j|\le 1/N$, by Dirichlet approximation. Hence
\begin{equation}\label{eq:positive}
 \frac1N\sum_{h=1}^{M}
 \sum_{\substack{k\in\Z\setminus\{0\}\\j\in\Z}}
 e^{-2\pi^2N^2(4h\xi k-j)^2-2k^2/N^2}
 \ \ge\ e^{-2\pi^2-2}\frac MN .
\end{equation}
At $M=N$ this positive sum is bounded away from zero for every $\xi$.
The lower bound does not apply to the signed error.

\subsection{The argument}
We average a centered observable before taking absolute values.
Write $h=mpq$, with $p$ and $q$ in widely separated prime ranges.
An exact identity in $G$ realizes the change of index as two consecutive
Hecke correspondences, followed by a bounded change in the diagonal time.
Each correspondence has many branches, whereas the index $m$ selects just
one. This discrepancy is the main issue in applying a Hecke estimate.

The proof uses the two primes differently. For a set of smaller primes
$q$ we put all their branches on one congruence cover. Over a fixed base
point the branches are independent under Haar measure. We use this to
bound a high moment of the average on the cover. A Hecke estimate at
the larger prime $p$ transfers the moment to a uniform choice of a
single projective direction modulo $p$.

Proposition~\ref{prop:coll} is the key arithmetic step. It compares the
direction selected by $m$ with a uniform direction modulo $p$, even
after conditioning on all the smaller-prime labels in our set. Write
$V_m$ for the primitive column that determines this direction.
Two indices $m\ne m'$ in the same class select the same line precisely
when $p\mid\det(V_m,V_{m'})$. The Diophantine hypothesis rules out a
zero determinant for the retained indices. Since the partition is fixed
before $p$ is chosen, we can average over the prime divisors of each
such determinant.

This gives an $O(\log N)$ bound for the second moment of the density
of the arithmetic law relative to the uniform-branch law. Under the
latter law the sixteenth moment of the small-prime average is
$O((\log N)^{-2})$ by Lemmas~\ref{lem:pointwise} and~\ref{lem:moment}.
Cauchy--Schwarz therefore gives a vanishing eighth moment under the
arithmetic law, without any independence assumption on the observed
directions. The last step is to remove the two prime weights
without losing uniform integrability in the cusp.

\section{From lattices to differences of squares}\label{sec:pairs}

We give the deduction of Theorem~\ref{thm:pc} first. Besides clarifying
the role of the cusp, the argument keeps track of both the parity
condition and the removed diagonal.

\begin{lem}\label{lem:joint}
Assume Theorem~\ref{thm:equid} at level one. If $c>0$ is fixed, the measures
\[
 \frac1N\sum_{1\le h\le cN}
       \delta_{(h/N,\Delta_N^{h\xi})}
 \quad\text{on }[0,c]\times\X
\]
converge weakly to $\dd t\dd\mu_1$. The convergence holds on any Borel
function continuous almost everywhere for the limiting measure and
bounded in modulus by $C(1+\htx{\Delta})$.
\end{lem}
\begin{proof}
For fixed $b\in(0,c]$, take $N'=\lfloor bN\rfloor$ in
Theorem~\ref{thm:equid}, with $\lambda=\log(N/N')$ and $\theta=\xi$.
This proves the assertion for products of $\ind_{[0,b]}$ and continuous
lattice tests of the stated growth. Subtraction and approximation by
step functions in $t$ give weak convergence, since the total masses also
converge. For the unbounded tests apply the same result at $b=c$ to
$\min(\htx{\Delta},R)$ and to $\htx{\Delta}$. The integrals of
$(\htx{\Delta}-R)_+$ therefore tend to zero in the iterated limit
$N\to\infty$, $R\to\infty$. This gives uniform integrability, so that
the bounded almost-everywhere continuity criterion applies after truncation.
\end{proof}

For positive integers $d,e$ and $0\le t\le 1/d$ put
\[
 \mathcal R_{d,e}(t)=I\times\left(\frac{dt}{e},\frac{2-dt}{e}\right],
 \qquad
 \Phi_{d,e}(t,\Delta)
 =\sum_{v\in\Delta\setminus\{0\}}\ind_{\mathcal R_{d,e}(t)}(v).
\]
All the rectangles lie in a fixed ball. The number of lattice vectors
in a ball of fixed radius is $O(1+\htx{\Delta})$. Indeed the parallel
lattice lines in the direction of a shortest vector have spacing
$\htx{\Delta}$, and along each line the spacing is $\sm{\Delta}$.
The shortest length is bounded above by an absolute constant.
By Siegel's formula \cite{Siegel}, for fixed $t$ almost no lattice has
a nonzero point on the boundary of the rectangle. Away from these
incidences the count is locally constant. In particular the hypotheses
of Lemma~\ref{lem:joint} hold.

\begin{proof}[Proof of Theorem~\ref{thm:pc} assuming Theorem~\ref{thm:equid}]
First count $1\le k<j\le N$. Write
\[
 u=j-k,\qquad v=j+k.
\]
The inverse change of variables is integral precisely when
$u\equiv v\pmod 2$. The remaining conditions are $1\le u\le N$ and
$u<v\le2N-u$. Let $C_{d,e}(I)$ count pairs in this region satisfying
$d\mid u$, $e\mid v$ and $\xi uv\in N^{-1}I+\Z$, without a parity
restriction. For $N>|I|$ we have exactly
\begin{equation}\label{eq:Cd}
 C_{d,e}(I)=\sum_{h\le N/d}\Phi_{d,e}(h/N,\Delta_N^{deh\xi}).
\end{equation}
In fact, substituting $u=dh$, $v=el$, the corresponding vector is
$(N(b+deh\xi l),l/N)^{\mathsf T}$ for a unique $b\in\Z$ whenever
the interval condition holds. The strict lower edge enforces $k>0$
after parity is imposed. Since $de\xi$ satisfies \eqref{eq:dioph},
Lemma~\ref{lem:joint} and Siegel's formula yield
\[
 \lim_{N\to\infty}\frac{C_{d,e}(I)}N
 =\int_0^{1/d}\vol(\mathcal R_{d,e}(t))\dd t
 =\frac{|I|}{de}.
\]
The identity
\[
 \ind_{u\equiv v\ (2)}
 =1-\ind_{2\mid u}-\ind_{2\mid v}+2\ind_{2\mid u}\ind_{2\mid v}
\]
now gives $|I|(1-\tfrac12-\tfrac12+2\cdot\tfrac14)=|I|/2$ for $j>k$.
Interchanging $j$ and $k$ replaces $I$ by $-I$ and gives the other half.
Taking $I=[-s,s]$ proves \eqref{eq:HB}.
\end{proof}

\section{Hecke averages on congruence covers}\label{sec:hecke}

\subsection{Notation, coordinates and balls}
For a prime $p$, write $\F_p=\Z/p\Z$ and let $\proj(\F_p)$ denote the
projective line over $\F_p$, the set of one-dimensional subspaces of
$\F_p^2$. We write $[a:c]$ for the line spanned by a nonzero column
$(a,c)^{\mathsf T}$. Its $p+1$ possible values are $[t:1]$ for
$t\in\F_p$ and $[1:0]$.

Write $\tau(x)=\tfrac12\log x$ for $x>0$; thus
$a_{\tau(x)}u_ta_{-\tau(x)}=u_{xt}$. We use the Euclidean operator
norm on matrices. A bounded test will be called Lipschitz if
\begin{equation}\label{eq:Lip}
 |F(w x)-F(x)|\le C_F\|w-1\|
 \qquad(x\in\X_s,\ w\in G,\ \|w-1\|\le 1/10).
\end{equation}
Left translates by a fixed compact set of elements of $G$ preserve a
uniform bound of this kind for uniformly bounded tests. Also
\begin{equation}\label{eq:alphavar}
 |\log\htx{wx}-\log\htx{x}|\ll\|w-1\|,
\end{equation}
by applying $w$ and $w^{-1}$ to shortest vectors.

Every $g\in G$ can be written $g=g_0\gamma$, with $\gamma\in\Gamma$ and
\begin{equation}\label{eq:reduced}
 g_0=k a_{-v}u_b,\quad k\in\SO(2),\quad |b|\le1/2,\quad b^2+e^{4v}\ge1.
\end{equation}
One obtains this region by inverting the standard upper half-plane
fundamental region. Here $\htx{g\Z^2}=e^v$, and
$\|g_0\|+\|g_0^{-1}\|\ll e^v$. The hyperbolic area element in the
coordinate $b+i e^{2v}$ gives
\begin{equation}\label{eq:haartail}
 \mu_s\{x:\htx{x}>H\}\ll H^{-2}\qquad(H\ge1).
\end{equation}
The constant is independent of $s$, by projection onto $\X$.

Let $d_s=[\Gamma:\Gamma_s]$. For $x=g\Gamma_s$ the map
$w\mapsto wx$ is injective on $\|w-1\|\le\delta$ if
$\delta\le c\,\htx{x}^{-2}$ for an absolute $c>0$. Indeed, a collision
implies
\[
 g_0^{-1}w_2^{-1}w_1 g_0\in \gamma\Gamma_s\gamma^{-1}\subset\Gamma,
 \qquad
 \|g_0^{-1}w_2^{-1}w_1 g_0-1\|\ll\delta\,\hh{x}.
\]
For $c$ small the integral matrix must be the identity. The image of
this ball has $\mu_s$-measure $\gg\delta^3/d_s$ since $\dim G=3$.

\subsection{The normalization of the operators}
For $p$ prime, $p\nmid s$, set
\begin{equation}\label{eq:Tp}
 T_p^{(s)}F(g\Gamma_s)=\frac1{p+1}
  \sum_{\eta\in\Gamma_s/\Gamma_{sp}}
      F(g\eta a_{-\tau(p)}\Gamma_s).
\end{equation}
We use cosets $\eta\Gamma_{sp}$ throughout. For $\zeta\in\Gamma_s$,
the condition $a_{\tau(p)}\zeta a_{-\tau(p)}\in\Gamma_s$ is precisely
$p s\mid\zeta_{21}$. Thus the summand is independent of the representative.
The cosets correspond to the projective first columns $\eta[1:0]$
in $\proj(\F_p)$. More generally, if $S=s\prod_{q\in\B}q$ for a finite
set of distinct primes not dividing $s$, the map
\begin{equation}\label{eq:crt}
 \Gamma_s/\Gamma_S\longrightarrow \prod_{q\in\B}\proj(\F_q),
 \qquad
 \eta\Gamma_S\longmapsto(\eta[1:0]\bmod q)_{q\in\B}
\end{equation}
is bijective. Its stabilizer is $\Gamma_S$, and transitivity follows
by the Chinese remainder theorem and surjectivity of reduction of
$\SL_2(\Z)$; one can lift elementary generators independently at the
indicated primes while reducing to the identity modulo $s$.
In particular $d_S=d_s\prod_{q\in\B}(q+1)$.

\begin{lem}[Uniform Hecke bound]\label{lem:uniform}
Let $s\ge1$ and let $p$ be a prime with $p\nmid s$. On the space
$L^2_0(\mu_s)$ of square-integrable functions on $\X_s$ of integral
zero, the operator defined in \eqref{eq:Tp} satisfies
\begin{equation}\label{eq:spectral}
 \|T_p^{(s)}\|_{L^2_0(\mu_s)\to L^2_0(\mu_s)}
 \le \frac{2\sqrt p\,p^{7/64}}{p+1}\le 2p^{-1/4}.
\end{equation}
\end{lem}
\begin{proof}
Under inversion, the branches in \eqref{eq:Tp} act on
$\Gamma_s\backslash G$ by left multiplication by
$p^{-1/2}D\eta^{-1}$, where $D=\operatorname{diag}(p,1)$.
We first identify their left cosets. After removing the common scalar,
the matrices $D\eta^{-1}$ have kernels $\eta[1:0]$ modulo $p$.
These run through all lines by \eqref{eq:crt}. The classical matrices
\[
 D,\qquad \begin{pmatrix}1&b\\0&p\end{pmatrix}
 \quad(0\le b<p)
\]
have the same list of kernels. If two matrices $A,B$ from these lists
have the same kernel, then $A\operatorname{adj}(B)$ vanishes modulo
$p$, since the image of $\operatorname{adj}(B)$ lies in that kernel.
Hence $AB^{-1}$ is integral of determinant one. It is upper triangular
modulo $s$ since both matrices are upper triangular and invertible
there. Thus $AB^{-1}\in\Gamma_s$, proving the identification.

For the adelic description let $K_0(s)$ be the image in
$\mathrm{PGL}_2(\mathbb A_f)$ of the matrices in
$\mathrm{GL}_2(\widehat{\Z})$ upper triangular modulo $s$, where
$\mathbb A_f$ denotes the finite adeles. Strong approximation for
$\SL_2$, together with the surjectivity of the determinant of this
integral subgroup onto $\widehat{\Z}^{\,\times}$ and the class number
one of $\mathbb Q$, identifies
\[
 \Gamma_s\backslash G \simeq
 \mathrm{PGL}_2(\mathbb Q)\backslash
 \mathrm{PGL}_2(\mathbb A)/K_0(s)
\]
via $g\mapsto[(g,1)]$; the real center $\{\pm1\}$ is already in
$\Gamma_s$. At $p\nmid s$ put $K_p=\mathrm{PGL}_2(\mathbb Z_p)$.
The inverses of the classical matrices above represent the elements of $(K_p D K_p)/K_p$: projectively $D^{-1}$ is conjugate
to $D$ by a permutation matrix, and the inverse matrices send
$\mathbb Z_p^2$, after multiplication by $p$, to the inverse images
of the distinct kernel lines. At every other finite place they lie
in the local level subgroup. Moving each rational inverse from the
finite coordinates to the real coordinate therefore gives exactly
the classical branches above. This identifies the action on the
full quotient, without imposing invariance under real rotations.

The usual spectral normalization divides the sum of the $p+1$ branches
by $\sqrt p$. Thus a normalized Hecke eigenvalue $\lambda(p)$ contributes
the multiplier $\sqrt p\,\lambda(p)/(p+1)$ in \eqref{eq:Tp}.

On the cuspidal spectrum, Kim--Sarnak \cite{KS} give
$|\lambda(p)|\le 2p^{7/64}$ for Maass forms, while Deligne \cite{Del}
gives $|\lambda(p)|\le2$ for holomorphic forms and hence also for
their conjugates. Since $p\nmid s$, the multiplier depends only on
the unramified representation at $p$. It is unchanged by the choice
of rotation type at infinity or of old vector at primes dividing $s$.

On the continuous spectrum, $\lambda(p)$ is the sum of two values
of unitary inducing characters, so $|\lambda(p)|\le2$. The residual
spectrum consists of the constants, which we have excluded.
Taking the essential supremum of the multipliers in the spectral
decomposition gives \eqref{eq:spectral} uniformly in $s$.
\end{proof}

\begin{lem}\label{lem:pointwise}
If $P\le p<2P$, $p\nmid s$, and $\htx{x}\le P^{1/80}$, then
\[
 \left|T_p^{(s)}f(x)-\mu_s(f)\right|
 \ll (C_f+\|f\|_\infty)d_s^{1/2}P^{-1/10}
\]
for every bounded Lipschitz $f$ as in \eqref{eq:Lip}. Here and below
$\mu_s(f)=\int f\dd\mu_s$.
\end{lem}
\begin{proof}
The ball of radius $\delta=P^{-1/10}$ about $x$ embeds for all sufficiently
large $P$, by the preceding injectivity estimate. Since
$T_p^{(s)}$ commutes with left translations, replacing its value at $x$
by its mean over the ball costs $O(C_f\delta)$. Apply
\eqref{eq:spectral} to $f-\mu_s(f)$ and Cauchy--Schwarz on the ball.
The resulting bound is
\[
 \ll C_f\delta+\|f\|_\infty d_s^{1/2}\delta^{-3/2}P^{-1/4}.
\]
Both powers of $P$ are $-1/10$.
\end{proof}

\subsection{A moment on the cover}
The next lemma is the reason for using a whole set of smaller primes.
It accommodates arbitrary bounded coefficients; in particular we can
keep the sharp end of the interval of summation.

\begin{lem}[Conditional moment estimate]\label{lem:moment}
Fix $r$ and a compact subset $\mathcal K$ of $G$. Let $\B$ be a set
of $k\ge1$ primes in $[Q,2Q)$ coprime to $r$, and $S=r\prod_{q\in\B}q$.
Suppose $\mu_r(F)=0$, $\|F\|_\infty\le1$. For $|b_q|\le1$, $v_q\in\mathcal K$
define
\begin{equation}\label{eq:A}
 A(g\Gamma_S)=\frac1k\sum_{q\in\B} b_q
 F(v_q g a_{-\tau(q)}\Gamma_r).
\end{equation}
Then for every integer $j\ge1$,
\begin{equation}\label{eq:moment}
 \int_{\X_S}|A|^{2j}\dd\mu_S\ll_j k^{-j}+Q^{-1/2}.
\end{equation}
If $F$ satisfies \eqref{eq:Lip}, the Lipschitz constant of $|A|^{2j}$
is bounded in terms of $j$, $C_F$ and $\mathcal K$ alone.
\end{lem}
\begin{proof}
Since $a_{\tau(q)}\Gamma_S a_{-\tau(q)}\subset\Gamma_r$, each summand
descends to $\X_S$. Given $x=g\Gamma_r$, the conditional Haar measure on
the fiber consists of the equally weighted $g\eta\Gamma_S$ with
$\eta\in\Gamma_r/\Gamma_S$. By \eqref{eq:crt} the projective columns
at the primes $q$ are independent. The $q$-summand before division by $k$
depends on just the $q$-column and has conditional expectation
\[
 B_q(x)=b_q(T_q^{(r)}F)(v_q x).
\]
If $B=k^{-1}\sum_q B_q$, then $|B|\le1$ and \eqref{eq:spectral}
with invariance of $\mu_r$ gives
\[
 \int_{\X_r}|B|^{2j}\dd\mu_r\le\|B\|_2^2
 \le\left(\frac1k\sum_q\|T_q^{(r)}F\|_2\right)^2\ll Q^{-1/2}.
\]
Conditionally on $x$, expand $(A-B)^j\overline{(A-B)}^{\,j}$.
By independence and centering, any tuple containing a prime exactly
once contributes zero. Each surviving tuple therefore contains at
most $j$ distinct primes. There are $O_j(k^j)$ such tuples, and each
term has modulus at most $2^{2j}k^{-2j}$. Thus the conditional
$2j$-th moment of $A-B$ is $O_j(k^{-j})$. Integrating and using
$|A|^{2j}\le 2^{2j-1}(|A-B|^{2j}+|B|^{2j})$ proves \eqref{eq:moment}.
Finally a
left displacement $w$ at $g$ acts on the $q$-summand by
$v_q w v_q^{-1}$, uniformly small for $w$ close to $1$. The Lipschitz
claim follows since $|A|\le1$.
\end{proof}

The estimate of the conditional mean by its $L^2$ norm is useful here:
one never has to restrict the height of the point between the two
Hecke correspondences.

\section{Marking the indices}\label{sec:mark}

Write $L=\log N$, $\ell=\log L$. All statements involving prime ranges
are for $N$ sufficiently large. For the larger and smaller primes,
respectively, take the full dyadic intervals $[P,2P)$ and $[Q,2Q)$
contained in
\begin{equation}\label{eq:ranges}
 [\exp(L^{2/3}),\exp(L^{3/4})],\qquad
 [\exp(L^{1/8}),\exp(L^{1/4})].
\end{equation}
Write $\PP_P,\QQ_Q$ for the corresponding sets of primes, and $K_P,K_Q$
for their cardinalities. Let $\PP,\QQ$ be the two unions. All these
primes are $N^{o(1)}$ and eventually coprime to the fixed $r$.

\subsection{An elementary weight}
For $\mathcal A=\PP$ or $\QQ$ set
\[
 d_{\mathcal A}(h)=\sum_{p\in\mathcal A}\ind_{p\mid h},\qquad
 \Lambda_{\mathcal A}=\sum_{p\in\mathcal A}\frac1p,\qquad
 w(h)=\frac{d_\PP(h)d_\QQ(h)}{\Lambda_\PP\Lambda_\QQ}.
\]
By Mertens' theorem,
$\Lambda_\PP\sim\ell/12$ and $\Lambda_\QQ\sim\ell/8$.
Discarding incomplete end blocks does not affect these asymptotics.

\begin{lem}\label{lem:weight}
Equip $\{1,\ldots,N\}$ with the uniform probability measure $\Prob$.
Write $\E$ for expectation with respect to this measure, so that
$\E f(h)=N^{-1}\sum_{h=1}^N f(h)$. Then
\begin{equation}\label{eq:weight}
 \E|w(h)-1|\ll\ell^{-1/2},\qquad
 \Prob\{w(h)<1/4\}\ll_A\ell^{-A}
\end{equation}
for every fixed $A>0$.
\end{lem}
\begin{proof}
Every fixed mixed moment of the two counts differs by $O(N^{-1+o(1)})$
from the same moment of sums of independent Bernoulli variables with
parameters $1/p$. Indeed, each tuple gives the density of multiples of
the product of its distinct primes, with error at most $1/N$, and there
are $N^{o(1)}$ tuples. The same comparison holds after centering since
the centering constants are $O(\ell)$. In the independent model a prime
occurring just once vanishes from each centered moment. Since any
positive absolute moment of a centered Bernoulli variable of integer
order at least two is $\ll1/p$, we get
\[
 \E|d_{\mathcal A}-\Lambda_{\mathcal A}|^{2j}\ll_j \Lambda_{\mathcal A}^j
 \qquad(j\ge1).
\]
Expand $w-1$ using the two centered counts and use Cauchy--Schwarz.
For the second assertion apply the moment estimate with $j\ge A$ to
the event that either count is less than half its mean parameter.
\end{proof}

\subsection{A block identity}
We shall prove the following estimate for the weight just introduced.
\begin{prop}\label{prop:weighted}
For $\mu_r(F)=0$, $\|F\|_\infty\le1$ and $C_F\le1$ in \eqref{eq:Lip},
uniformly in the parameters of Theorem~\ref{thm:equid},
\begin{equation}\label{eq:weighted}
 \left|\frac1N\sum_{h\le N} w(h)F(x_h)\right|\ll L^{-1/16}.
\end{equation}
\end{prop}

Fix a pair of blocks and put
\[
 D=PQ,\quad M=\lfloor N/D\rfloor,\quad
 z_m=a_{T+\tau(D)}u_{m\theta},\quad 1\le m\le M .
\]
The point of the chosen diagonal time is the identity
\begin{equation}\label{eq:exact}
 a_Tu_{mpq\theta}
 =a_{\tau(pq/D)}z_m a_{-\tau(p)}a_{-\tau(q)}.
\end{equation}
Indeed the two diagonal times on the left of $u_{m\theta}$ add to
$T+\tau(pq)$, and conjugation by $a_{\tau(pq)}$ multiplies the
unipotent coordinate by $pq$. In particular, $z_m$ is independent of
the choices of primes within the blocks, and $0\le\tau(pq/D)\le\log2$.

For uniform independent choices of $m\in[1,M]\cap\Z$, $p\in\PP_P$,
$q\in\QQ_Q$, it suffices to prove
\begin{equation}\label{eq:block}
 \left|\E_{m,p,q}\ind_{mpq\le N} F(x_{mpq})\right|\ll L^{-1/16}.
\end{equation}
In fact the left side of \eqref{eq:weighted} before taking absolute
values is the sum of the corresponding block averages with coefficients
\[
 \frac{M K_P K_Q}{N\Lambda_\PP\Lambda_\QQ}.
\]
Their sum is at most four since $K_P/P\le 2\sum_{p\in\PP_P}1/p$
and similarly for $Q$. Every choice of a marked prime in each range
dividing $h$ occurs exactly once, even if a marked prime divides $h$
to a higher power.

We may replace $\QQ_Q$ in \eqref{eq:block} by any subset
$\B\subset\QQ_Q$ of cardinality
\begin{equation}\label{eq:k}
 k=\lceil L^{1/4}\rceil .
\end{equation}
More precisely, a bound uniform over all these subsets implies
\eqref{eq:block} by averaging over the subsets. Their existence follows
from the prime number theorem. For this set fix
\begin{equation}\label{eq:S}
 S=r\prod_{q\in\B}q,\qquad
 \log d_S\ll_r L^{1/2}=o(\log P).
\end{equation}
This is where the separation in \eqref{eq:ranges} is used.

\subsection{Partition before selecting the large prime}
Let $\mathcal M$ consist of $1\le m\le M$ for which
$\htx{z_m\Z^2}\le P^{1/80}$. We shall use
\begin{equation}\label{eq:exceptionalm}
 \frac{M-|\mathcal M|}M\ll \ell^{5/2}P^{-1/40},
\end{equation}
proved independently in Section~\ref{sec:cusp}. For each $m\in\mathcal M$
reduce $z_m=g_m\gamma_m$, where $g_m$ is as in \eqref{eq:reduced} and
$\gamma_m\in\Gamma$. Make any fixed choices on the boundary.

Partition $\mathcal M$ according to the following data:
\begin{enumerate}
\item the coset $\gamma_m\Gamma_S$;
\item a grid of mesh $L^{-3}$ in the angle, $v$ and $b$ of $g_m$;
\item the values of $\ind_{mpq\le N}$ for \emph{all}
$(p,q)\in\PP_P\times\B$.
\end{enumerate}
In the real grid, two reduced points in the same cell satisfy
$\|g_m g_{m'}^{-1}-1\|\ll L^{-3}$: conjugating a change in $b$ by
$a_{-v}$ multiplies it by $e^{-2v}$, which is bounded above.
For the third datum the indicators are monotone in $m$, so their whole
vector has at most $1+K_P k$ possible values. The number of nonempty
classes therefore satisfies
\begin{equation}\label{eq:classes}
 \#\{C\}\le d_S L^{O(1)}(1+K_P k)=N^{o(1)} .
\end{equation}
The partition depends on the whole block $\PP_P$ but not on the
prime subsequently drawn from it. In particular, conditioning on the
class of $m$ leaves that prime uniform on $\PP_P$. Recording only
the cutoffs for the selected prime would not justify the average over
prime divisors of a fixed determinant in Proposition~\ref{prop:coll}.
Choose a representative $m_C$ in each nonempty class and abbreviate
$g_C=g_{m_C}$, $\gamma_C=\gamma_{m_C}$.

\section{The conditional distribution of a Hecke branch}\label{sec:cond}

We now compare the actual branch selected by $m$ with a uniform branch
at $p$. The comparison concerns a single random prime. A bound for
the joint distribution at all large primes would be much stronger than
what is used here.

\subsection{Separation over the rationals}
Write $\gamma_m=(V_m\ W_m)$, with primitive integral columns, and set
$R=e^{T+\tau(D)}\asymp N\sqrt D$, $U=P^{1/80}$.

\begin{lem}\label{lem:sep}
If $m\ne m'$ belong to $\mathcal M$, then
\[
 0<|\det(V_m,V_{m'})|\le N^{2+o(1)} .
\]
\end{lem}
\begin{proof}
Writing $\gamma_m=\left(\begin{smallmatrix}a&b\\c&d\end{smallmatrix}\right)$
we have
\[
 g_m=z_m\gamma_m^{-1}
 =\begin{pmatrix}
 R(d-m\theta c)&R(m\theta a-b)\\
 -c/R&a/R
 \end{pmatrix}.
\]
By \eqref{eq:reduced}, $\|g_m\|+\|g_m^{-1}\|\ll U$. Thus the norm of
the second row is between a constant times $U^{-1}$ and a constant
times $U$, and the first row has norm $O(U)$. Equivalently
\begin{equation}\label{eq:col}
 R/U\ll \|V_m\|\ll RU,\qquad
 \|W_m-m\theta V_m\|\ll U/R.
\end{equation}
The upper bound on the determinant follows. If the first columns
were proportional, they would be equal up to sign. Changing both
columns of one matrix by a common sign if necessary, let the two
first columns equal $V$. As both determinants are one, the difference
of the second columns is an integer multiple of $V$. Subtraction in
\eqref{eq:col} gives
\[
 \dist{(m-m')\theta}\ll U^2/R^2\le N^{-2+o(1)} .
\]
By \eqref{eq:pert} this also bounds $\dist{(m-m')\xi}$ up to a term
$N^{-2+o(1)}$. This contradicts \eqref{eq:dioph}, since
$1\le |m-m'|\le N$ gives a lower bound $cN^{1-\kappa}$ and
$3-\kappa>0$.
\end{proof}

\subsection{A conditional collision bound}
Choose $m$ uniformly from $\mathcal M$ and $p$ independently uniformly
from $\PP_P$. Write $C$ for the class of $m$, so its probability
is $|C|/|\mathcal M|$. Put
\[
 \pi_p(\gamma)=\gamma[1:0]\bmod p,\qquad
 \nu_{C,p}(v)=\frac{\#\{m\in C:\pi_p(\gamma_m)=v\}}{|C|}.
\]
Write $U_p$ for uniform probability on $\proj(\F_p)$ and
$\KL(\nu\Vert U)=\sum_v\nu(v)\log(\nu(v)/U(v))$, with zero summands
omitted.

\begin{prop}\label{prop:coll}
Let $\E_{C,p}$ denote expectation over the class of a uniform
$m\in\mathcal M$ and an independent uniform prime $p\in\PP_P$. Thus
\[
 \E_{C,p} f(C,p)
 =\sum_C\frac{|C|}{|\mathcal M|}
       \frac1{K_P}\sum_{p\in\PP_P} f(C,p),
\]
where the outer sum runs over the nonempty classes.
Uniformly in $P,Q$ and the choice of $\B$,
\begin{align}
 \E_{C,p}\sum_{v\in\proj(\F_p)}
       \frac{\nu_{C,p}(v)^2}{U_p(v)}&\ll L,\label{eq:collision}\\
 \E_{C,p}\KL(\nu_{C,p}\Vert U_p)&\le\log L+O(1).
       \label{eq:entropy}
\end{align}
\end{prop}
\begin{proof}
For fixed $C$, the left side of \eqref{eq:collision} before the class
average equals
\[
 \frac1{|C|^2}\sum_{m,m'\in C}\frac1{K_P}
   \sum_{p\in\PP_P}(p+1)\ind_{p\mid\det(V_m,V_{m'})}.
\]
Primitivity ensures that the projective coordinates are always defined.
For $m\ne m'$, Lemma~\ref{lem:sep} shows that at most
$O(L/\log P)$ primes from the block can divide the determinant.
Since $K_P\asymp P/\log P$, each such pair costs $O(L)$ in the inner
average. The diagonal contributes $O(P/|C|)$ after normalization.
Weighting the classes by size gives the bound
\[
 \ll L+\frac{P\,\#\{C\}}{|\mathcal M|}\ll L
\]
by \eqref{eq:classes} and \eqref{eq:exceptionalm}. To get
\eqref{eq:entropy}, apply Jensen's inequality first to the logarithm of
$\nu_{C,p}/U_p$ under $\nu_{C,p}$ and then over $(C,p)$.
\end{proof}

\subsection{The two probability measures}
Consider triples $(C,p,v)$ with $v\in\proj(\F_p)$. Both probability
measures below give $(C,p)$ the law of Proposition~\ref{prop:coll}.
They differ only in the conditional choice of the line $v$.
Under the reference measure $\mathbb P_0$ it is uniform; under the
arithmetic measure $\mathbb P_1$ it is the line $\pi_p(\gamma_m)$
for $m$ chosen uniformly from $C$. Explicitly,
\[
 \mathbb P_0(C,p,v)=\frac{|C|}{|\mathcal M|K_P}\,U_p(v),\qquad
 \mathbb P_1(C,p,v)=\frac{|C|}{|\mathcal M|K_P}\,\nu_{C,p}(v).
\]
For fixed $C,p$ we write
\[
 \E_{v\sim U_p} f(C,p,v)
 =\frac{1}{p+1}\sum_{v\in\proj(\F_p)} f(C,p,v).
\]
The expectations $\E_0$ and $\E_1$ with respect to $\mathbb P_0$
and $\mathbb P_1$, respectively, average over all three coordinates:
\[
 \E_0 f=\E_{C,p}\E_{v\sim U_p} f(C,p,v),\qquad
 \E_1 f=\E_{C,p}\sum_{v\in\proj(\F_p)}\nu_{C,p}(v)f(C,p,v).
\]
The density at $(C,p,v)$ is therefore $\nu_{C,p}(v)/U_p(v)$.
Equation \eqref{eq:collision} says exactly that
\begin{equation}\label{eq:density}
 \E_0\left(\frac{\dd\mathbb P_1}{\dd\mathbb P_0}\right)^2\ll L .
\end{equation}

For given $C,p$ choose $\eta\in\Gamma_S$ such that
$\pi_p(\gamma_C\eta)=v$ and put
\[
 \Psi_{C,p}(v)=g_C\gamma_C\eta a_{-\tau(p)}\Gamma_S .
\]
This is well defined: $\gamma_C$ permutes the projective lines modulo
$p$, and \eqref{eq:crt} at level $S$ identifies the choices of $\eta$
with the cosets of $\Gamma_{Sp}$ in $\Gamma_S$. In particular,
\begin{equation}\label{eq:reference}
 \E_{v\sim U_p} f(\Psi_{C,p}(v))
   =T_p^{(S)}f(g_C\gamma_C\Gamma_S).
\end{equation}
For the actual $m\in C$ we can take
$\eta=\gamma_C^{-1}\gamma_m\in\Gamma_S$. Consequently
\begin{equation}\label{eq:actual}
 z_m a_{-\tau(p)}\Gamma_S
   =(g_m g_C^{-1})\,\Psi_{C,p}(\pi_p(\gamma_m)).
\end{equation}
The left multiplier $g_mg_C^{-1}$ is within $O(L^{-3})$ of $1$, independently
of $p$. This identity is the point of recording the smaller level in
the partition.

\begin{proof}[Proof of Proposition~\ref{prop:weighted}, subject to
\eqref{eq:exceptionalm}]
For $C,p$ define $A_{C,p}$ by \eqref{eq:A}, taking
\[
 b_q=\ind_{m_C p q\le N},\qquad v_q=a_{\tau(pq/D)}.
\]
By \eqref{eq:exact} and the definition of the partition, for $m\in C$
we have the exact equality
\[
 \frac1k\sum_{q\in\B}\ind_{mpq\le N}F(x_{mpq})
   = A_{C,p}(z_m a_{-\tau(p)}\Gamma_S).
\]
Set $Z(C,p,v)=A_{C,p}(\Psi_{C,p}(v))$. We explain the choice of
moment. Since $k=\lceil L^{1/4}\rceil$, the term $k^{-j}$ in
Lemma~\ref{lem:moment} is $O(L^{-j/4})$. After Cauchy--Schwarz
the density bound \eqref{eq:density} costs $L^{1/2}$, so we need
$L^{1/2-j/8}=o(1)$, or $j>4$. We take $j=8$ to obtain the exponent
in \eqref{eq:weighted}.

Since $\htx{g_C\gamma_C\Z^2}\le P^{1/80}$, applying
Lemma~\ref{lem:pointwise} to $|A_{C,p}|^{16}$ in \eqref{eq:reference}
and using Lemma~\ref{lem:moment} with $j=8$ gives
\begin{align}
 \E_{v\sim U_p}|Z(C,p,v)|^{16}
 &\ll k^{-8}+Q^{-1/2}+d_S^{1/2}P^{-1/10}\notag\\
 &\ll L^{-2}.\label{eq:refmoment}
\end{align}
This is uniform in $C,p$: the Lipschitz constant for the sixteenth
power is bounded independently of the level. The last inequality uses
\eqref{eq:ranges}, \eqref{eq:k} and \eqref{eq:S}.

Cauchy--Schwarz on the joint reference space now yields
\begin{equation}\label{eq:transfer}
 \E_1|Z|^8
 \le \left(\E_0\left(\frac{\dd\mathbb P_1}{\dd\mathbb P_0}\right)^2\right)^{1/2}
       \big(\E_0|Z|^{16}\big)^{1/2}
 \ll L^{1/2} L^{-1}=L^{-1/2}.
\end{equation}
It follows that $\E_1|Z|\ll L^{-1/16}$. Restoring $g_m$ by
\eqref{eq:actual} costs $O(L^{-3})$ by \eqref{eq:Lip}. The removed
indices cost $O(\ell^{5/2}P^{-1/40})$ by \eqref{eq:exceptionalm}.
This proves \eqref{eq:block} with $q$ uniform in any $\B$ of size $k$.
Averaging over $\B$ and summing the blocks proves the proposition.
\end{proof}

\begin{rem}
The entropy estimate \eqref{eq:entropy} quantifies how much the
observed direction can differ from a uniform direction on average.
For the quantitative transfer in \eqref{eq:transfer} we used its
stronger second-moment form \eqref{eq:collision}. In particular we
have not added marginal entropies as if the directions were independent.
\end{rem}

\section{An arithmetic estimate in the cusp}\label{sec:cusp}

We need a tail bound at two different stages: for the initial indices
in \eqref{eq:exceptionalm}, and for the unbounded tests after removing
$w$. The latter use requires a loss of at most a fixed power of $\ell$.
Counting all factorizations of an integer instead of those in a short
interval would introduce an unnecessary power of $L$.

\subsection{Divisors of a primitive linear form}
To distinguish the divisor function below from a lattice, write
\[
 \cD(n)=\sup_{u\in\R}\#\{d\mid n:e^u<d\le e^{u+1}\}.
\]
The mean estimate of de la Bret\`eche and Tenenbaum
\cite[Thm.~1.1]{BT} is
\begin{equation}\label{eq:Hooley}
 \sum_{n\le x}\cD(n)\ll x(\log\log(10x))^{5/2} \qquad(x\ge1).
\end{equation}
We first extend this bound to the particular boxes which will occur
after lattice reduction.

\begin{ntlinear}
Fix $0<\beta\le1$, $0<\varepsilon<1/8$ and $A,B\ge1$.
Let $F$ be nonnegative on the positive integers, $F(1)=1$, and suppose
for coprime $m,n$ that
\[
 F(mn)\le F(m)\min\{A^{\Omega(n)},B n^{\varepsilon\beta/3}\},
\]
where $\Omega$ counts prime factors with multiplicity.
Let $Q(X)=uX+v$ with $u\ne0$ and $(u,v)=1$. If $x\ge2$,
$x\ge c_0\max(|u|,|v|)^\beta$ and $Q$ has no zero in $(x,2x]$, then
\[
 \sum_{x<n\le2x}F(|Q(n)|)
 \ll x\prod_{\substack{p\le x\\p\nmid u}}(1-1/p)
 \sum_{\substack{m\le x\\(m,u)=1}}\frac{F(m)}m .
\]
Both $c_0$ and the implied constant depend only on
$A,B,\varepsilon,\beta$.
\end{ntlinear}
\begin{proof}
Apply \cite[Cor.~3]{NT} with one polynomial, degree one and $y=x$.
The stated growth condition implies the required one since $\beta\le1$.
Primitivity excludes a fixed prime divisor and gives exactly one root
modulo $m$ if $(m,u)=1$, and none otherwise. The discriminant is one,
so the discriminant dependence in \cite[Thm.~1]{NT} is absolute.
\end{proof}

\begin{lem}\label{lem:box}
Fix $0<\rho\le1/4$. Let $N^\rho\le I,J\le N$ and let $a,b$ be coprime nonzero integers
with $\max(|a|,|b|)\le N^3$. Then
\begin{equation}\label{eq:box}
 \sum_{\substack{|i|\le I,\ |j|\le J\\ai+bj\ne0}}\cD(|ai+bj|)
       \ll IJ\ell^{5/2}.
\end{equation}
\end{lem}
\begin{proof}
Write $\tau_0(n)$ for the number of divisors of $n$.
The row $j=0$ contributes $I N^{o(1)}$ by the elementary divisor bound.
For a fixed nonzero $j$ put
\[
 d=(|a|,j),\qquad A_d=|a|/d,\qquad Q_j(X)=(aX+bj)/d .
\]
The polynomial $Q_j$ is primitive linear, so it has no fixed prime
divisor. Its root count modulo $m$ is $\ind_{(m,A_d)=1}$. We apply
the preceding linear estimate to
$F_d(m)=\cD(dm)/\cD(d)$. The relevant growth bounds hold uniformly:
\[
 F_d(mn)\le \tau_0(n)F_d(m),\qquad
 \tau_0(n)\le 2^{\Omega(n)},\qquad \tau_0(n)\ll_\delta n^\delta.
\]
Indeed, every divisor of $dmn$ can be written as a divisor of $dm$
times a divisor of $n$; fixing the latter just translates the interval
in logarithmic coordinates.

The resulting row estimate is
\begin{equation}\label{eq:row}
 \sum_{\substack{|i|\le I\\ai+bj\ne0}}\cD(|ai+bj|)
 \ll \frac{I}{\log N}\frac{A_d}{\varphi(A_d)}
       \sum_{\substack{m\le C I\\(m,A_d)=1}}\frac{\cD(dm)}m
\end{equation}
with $C$ absolute. To see uniformity, translate the row onto
$x<n\le 2x$ with $x=2\lfloor I\rfloor+1$. The translated polynomial
has height $O(N^4)$ and discriminant one. Since $x\gg N^\rho$, one
can take, for example, the height exponent $\beta=\rho/8$ and the auxiliary
exponent $\varepsilon=\rho/4$ in the linear estimate. Its Euler product is
$\prod_{p\le x,\,p\nmid A_d}(1-1/p)\ll A_d/(\varphi(A_d)\log N)$.
Multiplying the result by $\cD(d)$ proves \eqref{eq:row}. If a zero
occurs then $A_d=1$ by primitivity. Omitting the zero, bound the two
parts by twice the sum over $1\le m\le x$ of $\cD(dm)$, and apply
the same estimate with polynomial $n-x$ on $x<n\le2x$.

Inclusion-exclusion bounds the number of nonzero rows for this $d$ by
\[
 \ll \frac Jd\frac{\varphi(A_d)}{A_d}+\tau_0(A_d).
\]
The second term summed against \eqref{eq:row} over $d\mid a$ contributes
$I N^{o(1)}$ since all arguments are polynomial in $N$.
For the first term the totient factors cancel. In the remaining sum
over $d\mid a$ and $(m,A_d)=1$, the integer $n=dm$ determines
$d=(n,|a|)$. There is therefore no multiplicity in the harmonic sum.
The total is
\[
 \ll I N^{o(1)}+\frac{IJ}{\log N}
       \sum_{n\le C|a|I}\frac{\cD(n)}n
 \ll IJ\ell^{5/2}
\]
by partial summation in \eqref{eq:Hooley}.
\end{proof}

\subsection{Counting indices with a short vector}
We use the two-parameter lattices of \cite[\S4.3]{Hil},
\[
 \Delta_{P,Q}^\theta=
 \begin{pmatrix}P&0\\0&Q\end{pmatrix}u_\theta\Z^2
 =\sqrt{PQ}\,a_{\frac12\log(P/Q)}u_\theta\Z^2 .
\]

Throughout the rest of the proof put
\[
 \delta=3/\kappa-1>0,\qquad \rho=\delta/2,\qquad \omega=\delta/10.
\]
The gap $\delta$ controls both the short side of the reduced box and
the total contribution from exceptionally deep excursions.

\begin{lem}\label{lem:cusp}
Let $1\le E\le \exp(2L^{3/4})$ and $R\asymp N\sqrt E$. Then
\begin{equation}\label{eq:tail}
 \#\{1\le n\le N/E:\htx{\Delta_R^{n\theta}}>H\}
       \ll\frac{N}{EH^2}\ell^{5/2}
       \qquad(1\le H\le N^\omega).
\end{equation}
For $E=1$ and $H>N^\omega$ the same count is at most
$N^{o(1)}(N/H^2+N^{1-\delta}/H)$, uniformly in $H$. Both conclusions hold with
\eqref{eq:dioph} and \eqref{eq:pert}.
\end{lem}
\begin{proof}
The condition on $\alpha$ gives an integral vector $(b,k)\ne(0,0)$
with $R^2(b+kn\theta)^2+R^{-2}k^2<H^{-2}$.
Here $k\ne0$ for large $N$, so changing the sign if needed yields
\begin{equation}\label{eq:prod}
 1\le k\le C_1 N\sqrt E/H,\qquad
 \dist{kn\theta}\le W:=C_1/(N\sqrt E H).
\end{equation}

We first record a common estimate. For $X\ll N^2/H$, in the lattice
$\Delta^\theta_{1/W,1/X}$ any vector of length $1/V\le1$ has
$0<|j|\le X/V$ and $\dist{j\xi}\le(W+XN^{-3+\eta_N})/V$.
Thus \eqref{eq:dioph} implies
\begin{equation}\label{eq:gain}
 V^\kappa\ll X^{\kappa-1}(W+XN^{-3+\eta_N})
 \ll N^{2\kappa-3+o(1)}H^{-\kappa},
 \qquad V\ll N^{1-\delta+o(1)}/H.
\end{equation}

First take $E=1$, $H>N^\omega$ and $X=C_1N^2/H$.
The products $j=kn$ give nonzero lattice points in the square
$[-1,1]^2$. Write $\lambda_1\le\lambda_2$ for the reduced basis
lengths as below. The count is
$O(XW+\lambda_1^{-1})$: indeed, in basis coordinates there are
$O(1+\lambda_i^{-1})$ choices in each direction, and if a nonzero
point occurs then $\lambda_1\le\sqrt2$. In that case
\eqref{eq:gain} still holds for $V=\lambda_1^{-1}$, since a vector
of length at most $\sqrt2$ with $j=0$ must be zero.
Each product has $N^{o(1)}$ factorizations. This proves the large
height bound, including the case where all points are collinear.

Now let $1\le H\le N^\omega$. The indices $n\le N/(EH^2)$ have an
acceptable total contribution. Cover the others by
\[
 \frac{sN}{2E}<n\le\frac{sN}E,\qquad
 s=2^{-i}\ge H^{-2},\quad i\ge0 .
\]
On such a block set
\[
 X=C_1sN^2/(\sqrt E H),\qquad K=XW\asymp sN/(EH^2).
\]
For each admissible product $j=kn$ there are at most $\cD(j)$ choices
of $n$, since the ratio of the endpoints is $2<e$. It suffices to prove
\begin{equation}\label{eq:sumdelta}
 \sum_{\substack{1\le j\le X\\\dist{j\theta}\le W}}\cD(j)
       \ll K\ell^{5/2},
\end{equation}
as the resulting bounds sum geometrically in $s$.

The lattice $\Delta^\theta_{1/W,1/X}$ has covolume $1/K$. Its vectors
are
\[
 \left(\frac{j\theta-b}{W},\,\frac jX\right)^{\mathsf T},
 \qquad j,b\in\Z .
\]
We seek points in $[-1,1]\times(0,1]$. Here $X\ll N^2/H$,
so \eqref{eq:gain} applies.

Take a reduced basis in dimension two, of lengths $\lambda_1\le\lambda_2$.
Its angle has sine bounded below, $\lambda_1$ is the shortest length
and $\lambda_1\lambda_2\asymp1/K$. For instance, take a shortest
primitive vector, complete it to a basis and reduce the projection of
the second vector onto the first to at most half its length.
Since $s\ge H^{-2}$, we have $K\gg N^{1-4\omega-o(1)}$.
In particular $\lambda_1\ll K^{-1/2}<1$, and \eqref{eq:gain} gives
\[
 \lambda_1^{-1}\ll N^{1-\delta+o(1)},\qquad
 \lambda_2^{-1}\gg K\lambda_1\gg N^{\delta-4\omega-o(1)}
 \gg N^\rho .
\]
In basis coordinates the required points lie in a box
$|i|\le I,\ |l|\le J$ with
$I\asymp\lambda_1^{-1}$, $J\asymp\lambda_2^{-1}$.
In particular $IJ\asymp K$ and $N^\rho\le I,J\le N$ for large $N$.

The integer $j$ in these coordinates is $ai+bl$ with $(a,b)=1$,
since the change of basis on the original integer coordinates is
unimodular. Both coefficients are $O(X)$, by the length bounds.
Neither vanishes, since a nonzero vector with $j=0$ has length
at least $1/W$. Enlarging to the entire box and omitting zero values
of the linear form, Lemma~\ref{lem:box} proves \eqref{eq:sumdelta}.
\end{proof}

To obtain \eqref{eq:exceptionalm}, take $E=D$, $R=e^{T+\tau(D)}$
and $H=P^{1/80}$ in Lemma~\ref{lem:cusp}. The parameter restrictions
follow from \eqref{eq:ranges}. Dividing by $M\sim N/D$ gives exactly
the asserted bound, completing the proof of Proposition~\ref{prop:weighted}.

\section{Removal of the prime weights}\label{sec:unweight}

\begin{proof}[Proof of Theorem~\ref{thm:equid}]
For any fixed bounded Lipschitz $F$, subtract its integral and rescale
to meet the hypotheses of Proposition~\ref{prop:weighted}.
The first estimate in \eqref{eq:weight} gives
\begin{equation}\label{eq:bounded}
 \frac1N\sum_{h=1}^N F(x_h)-\mu_r(F)
 \ll (\|F\|_\infty+C_F)\ell^{-1/2}.
\end{equation}
In particular we have convergence for continuous compactly supported
functions, by uniform approximation by smooth functions.

For the unbounded tests we need more than \eqref{eq:bounded} applied
at a growing cutoff. Let $H\ge2$ and take a function $\psi_H$ of
$\log\htx{x}$ which is zero for $\htx{x}\le H/2$, one for
$\htx{x}\ge H$ and linear between the two log heights.
Its Lipschitz constant is bounded independently of $H$ by
\eqref{eq:alphavar}, and $\mu_r(\psi_H)\ll H^{-2}$ by
\eqref{eq:haartail}. Since $w$ is nonnegative, the second estimate
in \eqref{eq:weight} gives, for each fixed $A>0$,
\begin{align}
 \frac1N\#\{h\le N:\htx{x_h}>H\}
 &\le\frac4N\sum_{h\le N}w(h)\psi_H(x_h)+O_A(\ell^{-A})\notag\\
 &\ll_A H^{-2}+\ell^{-A}.\label{eq:medium}
\end{align}
Indeed, apply Proposition~\ref{prop:weighted} to a constant multiple
of $\psi_H-\mu_r(\psi_H)$, using $\E w\ll1$ and
$L^{-1/16}\ll_A\ell^{-A}$. Positivity has replaced the loss
$\ell^{-1/2}$ by an arbitrarily large inverse power of $\ell$
in this upper bound.

For fixed $B\ge2$ consider the shells $H<\htx{x_h}\le2H$ with
$H=2^jB$, $j\ge0$. Multiply their frequency bounds by $2H$ and sum.
For $H\le\ell^6$ use \eqref{eq:medium} with $A=12$.
For $\ell^6<H\le N^\omega$ use \eqref{eq:tail} with $E=1$,
$R=e^T$. For larger $H$ use the final assertion of Lemma~\ref{lem:cusp}.
There are only $O(\log N)$ nonempty shells since
$\alpha(x_h)\ll N$ by the two coordinates of a lattice vector.
Thus the second term of the large height estimate costs at most
$N^{-\delta+o(1)}$ after summation. This gives
\begin{equation}\label{eq:UI}
 \frac1N\sum_{\substack{h\le N\\\htx{x_h}>B}}\htx{x_h}
 \ll B^{-1}+\ell^{-6}+\ell^{5/2-6}+N^{-\omega+o(1)}.
\end{equation}
The corresponding integral against $\mu_r$ is $O(B^{-1})$.
Height sublevel sets are compact, by \eqref{eq:reduced} and finiteness
of the cover. Apply compactly supported convergence with a continuous
height cutoff at $B$, then let $B\to\infty$. All estimates are uniform
in the parameters specified in \eqref{eq:pert} and in bounded $\lambda$.
\end{proof}

\end{document}